\documentclass[12pt]{amsart}
\usepackage{mathrsfs}
\usepackage{txfonts}
\usepackage{amssymb}
\usepackage{color}
\makeatletter \@mparswitchfalse \makeatother
\newtheorem{theorem}{Theorem}[section]
\newtheorem{lemma}{Lemma}[section]

\newtheorem{proposition}{Proposition}[section]

\def\eqref#1{(\ref{eq#1})}
\def\eqlabel#1{\label{eq#1}}
\newcommand{\M}{\mathcal M}
\newcommand{\A}{\mathfrak A}
\newcommand{\D}{\mathfrak D}

\newcommand{\T}{\mathbb T}
\newcommand{\ii}{\mathrm{i}}

\newcommand{\Rea}{\operatorname{Re}}
\numberwithin{equation}{section}
\begin{document}

\title[]{Subdiagonal algebras and finite nests}
\date{}
\author[ ]{Guoxing Ji }
  \address{School  of Mathematics and Statistics,
  Shaanxi Normal University,
  Xian , 710119, People's  Republic of  China}
  \email{gxji@snnu.edu.cn}
 \thanks{This research was supported by the National Natural    Science Foundation of China(No. 12271323)}.

\begin{abstract}
Let $\A$ be a subdiagonal algebra in a von Neumann algebra $\M$ with respect to a faithful normal expectation $\Phi$.
If $\A+\A^*=\M$ algebraically, then the center $Z(\M)$ is contained
in the diagonal $\A\cap\A^*$. Consequently, $\A$ decomposes along
the central type projections of $\M$.
Using this decomposition, we prove that $\A+\A^*=\M$ if and only if
$\A$ is the nest subalgebra associated with a finite nest in $\M$.
By contrast, when $\A+\A^*$ is only $\sigma$-weakly dense in $\M$,
the type decomposition of $\M$ need not restrict to $\A$, even when
$\A$ is maximal subdiagonal. For each $0<\lambda<1$ we
construct such an algebra $\A_\lambda$ in a von Neumann algebra with
separable predual whose three nonzero central type projections all lie
outside $\A_\lambda +\A_\lambda^*$. The type III summand is the tensor
product of an abelian von Neumann algebra with a factor of type
$\mathrm{III}_\lambda$.
\end{abstract}
 \subjclass[2020]{46L52, 47L35}
\renewcommand{\subjclassname}{\textup{2020} Mathematics Subject Classification}


\keywords{von Neumann algebra, subdiagonal algebra, algebraic  sum,  central decomposition, finite nest.}
\maketitle
\section{Introduction}

Arveson introduced subdiagonal algebras in \cite{Arv} as a
noncommutative analogue of classical analytic function algebras.
Let $\M$ be a nonzero von Neumann algebra with identity $I$ on a complex Hilbert space
$\mathcal H$, and let $\A$ be a $\sigma$-weakly closed unital
subalgebra of $\M$. Write $\D=\A\cap\A^*$ for the diagonal of $\A$,
and let $\Phi:\M\to\D$ be a faithful normal conditional expectation.
We say that $\A$ is subdiagonal with respect to $\Phi$ if $\Phi$ is
multiplicative on $\A$ and $\A+\A^*$ is $\sigma$-weakly dense in $\M$.
We say that $\A$ is maximal subdiagonal if it is maximal under
inclusion among the subdiagonal algebras in $\M$ associated with
the same conditional expectation $\Phi$.

When does the type decomposition of $\M$ restrict to $\A$?
More generally, for a central projection $z\in\M$, the decomposition
$\M=z\M\oplus(I-z)\M$ restricts to a decomposition
$\A=z\A\oplus(I-z)\A$ if and only if $z\in\D$.
Indeed, if $z\in\D$, then $za$ and $(I-z)a$ belong to $\A$ for
every $a\in\A$. Conversely, if $z\A\subseteq\A$, then
$z=zI\in\A$, and hence $z\in\D$ since $z=z^*$.

We first consider the algebraic equality
\begin{equation}\eqlabel{f11}
\A+\A^*=\M.
\end{equation}
Under \eqref{f11}, the diagonal $\D$ contains the center $Z(\M)$,
so the type decomposition of $\M$ restricts to $\A$.
Ji, Ohwada and Saito proved a finite-dimensional triangularization
theorem under this hypothesis \cite[Theorem~2.1]{JOSTri}.
For a finite nest of projections
$\mathcal N=\{0=P_0<P_1<\cdots<P_n=I\}$ in $\M$, the associated
nest subalgebra is
\begin{equation}\eqlabel{f12}
\operatorname{Alg}_{\M}\mathcal N
=\{x\in\M:(I-P_k)xP_k=0 \text{ for } 0\leq k\leq n\}.
\end{equation}
Writing $E_k=P_k-P_{k-1}$, we see that
$\operatorname{Alg}_{\M}\mathcal N$ is subdiagonal with respect to
the conditional expectation
\[
\Phi_{\mathcal N}(x)=\sum_{k=1}^n E_kxE_k,\qquad x\in\M,
\]
and satisfies \eqref{f11}. Our main theorem shows that every
subdiagonal algebra satisfying \eqref{f11} arises in this way.

Put $\A_0=\A\cap\ker\Phi$. For each positive integer $r$, let
$\A_0^r$ denote the linear span of all products of $r$ elements
of $\A_0$. Under \eqref{f11}, we have the algebraic direct sum
\[
\M=\A_0\oplus\D\oplus\A_0^*.
\]
Let $T:\M\to\A_0$ be the corresponding coordinate projection, so that
$T(a+d+b^*)=a$ for $a,b\in\A_0$ and $d\in\D$.
Let $H_m=\sum_{k=1}^m k^{-1}$ denote the $m$-th harmonic number.

\begin{theorem}\label{thm:main}
Let $\M$ be a   von Neumann algebra, and let $\A$ be a
$\sigma$-weakly closed subdiagonal algebra in $\M$ with respect to
  $\Phi $. Suppose that \eqref{f11} holds. Then there exists
a finite nest
\[
\mathcal N=\{0=P_0<P_1<\cdots<P_n=I\},\qquad P_k\in\D,
\]
such that $\A=\operatorname{Alg}_{\M}\mathcal N$.
If $C>0$, $\|T\|\leq C$, and $m$ is a positive integer satisfying
\begin{equation}\eqlabel{eq:main-index}
H_m-\frac{m}{m+1}>\pi C,
\end{equation}
then the nest can be chosen with $n\leq 2^m-1$.
\end{theorem}

In the final section we show that, under the usual $\sigma$-weak
density assumption, the type decomposition of $\M$ need not restrict
to $\A$, even when $\A$ is maximal subdiagonal. In our example, all
three central type projections of $\M$ are nonzero and none
belongs to $\A$.
\section{Preliminaries and central decomposition}\label{sec:prelim}
To show that the type decomposition of $\M$ restricts to $\A$
under \eqref{f11}, we first prove that $Z(\M)\subseteq\D$.
The following observation applies to any norm-closed unital
subalgebra of $\M$. See also the finite-dimensional argument in \cite[Lemma~2.3]{JOSTri}.
\begin{proposition}\label{prop:center}
Let $\A$ be a norm-closed unital subalgebra of $\M$ and let
$z\in Z(\M)$ be a projection. Then
\[
             z\in\A+\A^* \quad\Longleftrightarrow\quad z\in\A\cap\A^* .
\]
In particular, \eqref{f11} implies $Z(\M)\subseteq\A\cap\A^*$.
\end{proposition}
\begin{proof}
Write $z=u+v^*$ and set $c=(u+v)/2\in\A$. Since $z=z^*$, we have
$c+c^*=z$. Centrality of $z$ gives $cc^*=c^*c$. The real
part of $c$ equals $I/2$ on the range of $z$ and vanishes on the
range of $I-z$. Thus the spectrum of
$c$ is contained in the union of two disjoint compact vertical
segments on the lines $\Rea w=1/2$ and $\Rea w=0$. On these segments
let $f$ take the values $1$ and $0$, respectively.  Let $K$ be the union of the two segments. Since $f$ extends
holomorphically to a neighborhood of $K$ and $\mathbb C\setminus K$
is connected, $f$ is a uniform limit of polynomials on $K$ by
Runge's theorem. The normal functional
calculus gives $f(c)=z$, whence $z\in\A$. Since $z=z^*$, it belongs
to $\A\cap\A^*$. The reverse implication is immediate. Under
\eqref{f11}, all central spectral projections lie in $\A\cap\A^*$.
Norm approximation by their linear span proves the last assertion.
\end{proof}

For the rest of this section and through Section~\ref{sec:nest}, assume
\eqref{f11}. Write $\mathfrak A_0=\mathfrak A\cap\ker\Phi$.

\begin{lemma}\label{lem:splitting}
For each $x\in\mathcal M$ there is a unique decomposition
\begin{equation}\eqlabel{eq:coordinate-splitting}
 x=T(x)+\Phi(x)+R(x),\qquad R(x)=T(x^*)^*,
\end{equation}
where $T(x)\in\mathfrak A_0$ and $R(x)\in\mathfrak A_0^*$.
The three coordinates are bounded normal $\mathfrak D$-bimodule
projections, $\ker T=\mathfrak A^*$, and $P=T+\Phi$ projects onto
$\mathfrak A$.
\end{lemma}
\begin{proof}
Multiplicativity makes $\mathfrak A_0$ a two-sided ideal of
$\mathfrak A$, and $\mathfrak A=\mathfrak A_0\oplus\mathfrak D$.
By \eqref{f11},
\begin{equation}\eqlabel{f21}
 \mathcal M=\mathfrak A_0\oplus\mathfrak D\oplus\mathfrak A_0^* .
\end{equation}
Indeed, $\mathfrak A_0\cap\mathfrak A^*=\{0\}$, and $\Phi$
annihilates both off-diagonal terms.   Uniqueness gives
bimodularity and the relation $R(x)=T(x^*)^*$.

Since $\mathcal M=\mathfrak A_0\oplus\mathfrak A^*$ is a direct sum
of closed subspaces, the coordinate projection $T$ onto $\mathfrak A_0$
is bounded.

Suppose that $x_\alpha\to x$ and $T(x_\alpha)\to y$ in the
$\sigma$-weak topology. Since $\mathfrak A_0$ and $\mathfrak A^*$
are $\sigma$-weakly closed, passing to the limit in
\[
T(x_\alpha)\in\mathfrak A_0,\qquad
x_\alpha-T(x_\alpha)\in\mathfrak A^*
\]
gives $y\in\mathfrak A_0$ and $x-y\in\mathfrak A^*$. By uniqueness
of the decomposition, $T(x)=y$. Thus the graph of $T$ is
$\sigma$-weakly closed. Since $\mathcal M=(\mathcal M_*)^*$, the
dual Banach space case of McIntosh's closed graph theorem
\cite[Theorem~1]{McIntosh} shows that $T$ is $\sigma$-weakly
continuous. The identity $R(x)=T(x^*)^*$ gives the same conclusion
for $R$.
 \end{proof}
\begin{proposition}\label{prop:prelim}
The following facts hold.

$(1)$  $\mathfrak{A}$ is maximal subdiagonal with respect to $\Phi$.

$(2)$ $Z(\mathcal{M})\subseteq \mathfrak{D}$.

 $(3)$ For every nonzero projection $p\in \mathfrak{D}$, the algebra $p\mathfrak{A}p$ is subdiagonal in $p\mathcal{M}p$ with expectation $\Phi_p=\Phi|_{p\mathcal{M}p}$ onto $p\mathfrak{D}p$, and satisfies the algebraic sum condition \eqref{f11}. In particular,  $(p\mathfrak A p)_0=p\mathfrak{A}_0p$ and   $T_p=T|_{p\mathcal{M}p}$, with $\|T_p\|\leq\|T\|$.
\end{proposition}
\begin{proof}
(1) Let $\mathfrak A_m$ be the maximal extension for $\Phi$
\cite[Theorem~2.2.1]{Arv}. If $x\in\mathfrak A_m$, then
$\Phi(xb)=0$ for $b\in\mathfrak A_0$ by multiplicativity. Since
$T(x)+\Phi(x)\in\mathfrak A$, equation~\eqref{eq:coordinate-splitting}
gives $\Phi(R(x)b)=0$ for every such $b$. Taking $b=R(x)^*$ and
using faithfulness gives $R(x)=0$. Thus $x=T(x)+\Phi(x)\in\mathfrak A$.

(2) Apply Proposition~\ref{prop:center}.

(3) Since $p\in\mathfrak D$, $p\mathfrak{A}p=\mathfrak{A}\cap p\mathcal{M}p$ is a $\sigma$-weakly closed subdiagonal algebra with respect to $\Phi_p$. Compressing \eqref{f11} and \eqref{eq:coordinate-splitting}
gives the asserted algebraic sum decomposition and the
corresponding coordinate identities.
\end{proof}

Let $z_{\mathrm I},z_{\mathrm {II}},z_{\mathrm {III}}$ denote the canonical central type projections of $\mathcal{M}$. Proposition~\ref{prop:prelim} gives $z_j\in \mathfrak{D}$ and hence
\begin{equation}\eqlabel{eq:type-split}
\mathcal{M}=\bigoplus_{j=\mathrm I,\mathrm {II},\mathrm {III}}z_j\mathcal{M},
\qquad \mathfrak{A}=\bigoplus_j z_j\mathfrak{A},\qquad \mathfrak{A}_0=\bigoplus_j z_j\mathfrak{A}_0.
\end{equation}
For each $z_j\ne0$, the algebra $z_j\A=\A\cap z_j\M$ is subdiagonal
in $z_j\M$ with respect to $\Phi|_{z_j\M}$, with diagonal $z_j\D$.
It satisfies $z_j\A+(z_j\A)^*=z_j\M$, and its analytic coordinate
$T_j=T|_{z_j\M}$ satisfies $\|T_j\|\leq\|T\|$.
\begin{lemma}\label{lem:factorization}
For every positive invertible $h\in \mathcal{M}$ there is $b\in \mathfrak{A}$ with $b^{-1}\in \mathfrak{A}$ and $h=b^*b$.
\end{lemma}
 \begin{proof}
Put $L=T+\Phi/2$, so $L(x)+L(x)^*=x$ for every self-adjoint element  $x=x^*\in\mathcal M$. Choose $0<r<1$ so that $ r<\frac1{4\|L\|}$ and set
\begin{equation}\eqlabel{self-adjoint}
A_r=\{a\in\mathfrak A: \|a\|\leq r\}\text{  and }
 B_r=\left\{e\in\mathcal M: e=e^* ,\ \|e\|<\frac{r}{4\|L\|}\right\}.
 \end{equation}  For any $e\in B_r$,
   we define $\psi(u)=L(e-u^*u)$ for every $u\in A_r$. Then
$$\|\psi(u)\|\leq \|L\|(\|e\|+\|u\|)\leq  \|L\|(\frac{r}{4\|L\|}+r^2)\leq \frac{r}{4}+\frac{r}{4}\leq r. $$
That is, $\psi$ is a map on $A_r$.  Moreover,  for any $u,v\in A_r$,
\begin{align*}
&\ \ \ \ \|\psi(u)-\psi(v)\|=\|L(e-u^*u)-L(e-v^*v)\|\\
&\leq \|L\|\|u^*u-v^*v\|\\
&<2\|L\|r\|u-v\|<\frac12\|u-v\|.\end{align*}It follows from Banach fixed point theorem that  there exists a  point  $u\in A_r$ such that $\psi(u)=L(e-u^*u)=u$. This implies that,
$u+u^*=e-u^*u$. Hence $I+e=I+u+u^*+u^*u=(I+u)^*(I+u)$.
  It is trivial that  $(1+u)^{-1}\in \mathfrak{A}$ since $\|u\|<1$. Thus $I+e$ has a factorization in $\mathfrak A$ for every $e\in B_r$.

  Now  we take any invertible positive element  $h\in\mathcal M$  and set  $h_t=(1-t)I+th$ for $t\in [0,1]$.  Then there is  $0<\mu<1$ with $h_t\geq\mu I$ for all $t\in[0,1]$. Choose a partition $0=t_0<\cdots<t_l=1$ such that  $\|h_{t_{k+1}}-h_{t_k}\|< \frac{r\mu}{4\|L\|}$.  Note that $\|h_{t_1}-h_{t_0}\|=\|h_{t_1}-I\| <\frac{r\mu}{4\|L\|}<\frac{r}{4\|L\|}. $ Then $h_{t_1}-h_{t_0}\in B_r$ and  $h_{t_1}=I+(h_{t_1}-I)=b_1^*b_1$
   with $b_1, b_1^{-1}\in\mathfrak A$.
     If $h_{t_k}=b_k^*b_k$ with $b_k,b_k^{-1}\in \mathfrak{A}$, then $(h_{t_k})^{-1}=(b_k)^{-1}(b_k^{-1})^*$ and  $  \|b_k^{-1}\|^2=\|(b_k)^{-1}(b_k^{-1})^*\|=\|(h_{t_k})^{-1}\|<\mu^{-1}.$
      Moreover,  $(b_k^{-1})^{*}h_{t_{k+1}}b_k^{-1}-I= (b_k^{-1})^{*}\left(h_{t_{k+1}}-h_{t_k}\right)b_k^{-1}.$ Then
\begin{align*}
&\ \ \ \ \|(b_k^{-1})^{*}h_{t_{k+1}}b_k^{-1}-I\|= \| (b_k^{-1})^{*}\left(h_{t_{k+1}}-h_{t_k}\right)b_k^{-1} \|\\
& \leq   \| (b_k^{-1})^{*}\| \|h_{t_{k+1}}-h_{t_k}\|\|b_k^{-1}  \|=\|b_k^{-1}\|^2  \|h_{t_{k+1}}-h_{t_k}\|\\
 & \leq\mu^{-1}\|h_{t_{k+1}}-h_{t_k}\|<\frac{r}{4\|L\|}.
\end{align*}
It follows  again that $ (b_k^{-1})^{*}h_{t_{k+1}}b_k^{-1}-I \in B_r$ and
$$   (b_k^{-1})^{*}h_{t_{k+1}}b_k^{-1}=I+\left( (b_k^{-1})^{*}h_{t_{k+1}}b_k^{-1}-I\right)=g_k^*g_k$$ with $g_k,g_k^{-1}\in \mathfrak A$.
  Let  $b_{k+1}=g_kb_k$. We have $h_{t_{k+1}}=b_{k+1}^*b_{k+1}$ with  $b_{k+1}, b_{k+1}^{-1}\in\mathfrak A$. In particular, $h=h_{t_l}=b_l^*b_l$ with $b_l,b_l^{-1}\in\mathfrak A$.
\end{proof}

\begin{lemma}\label{lem:spectral}
Let  $C>0$ with $\|T\|\leq C$ and  $a\in \mathfrak{A}_0$. Then $a$  is quasinilpotent, and for every invertible $h\in \mathcal{M}$ and polynomial $f$ with $f(0)=0$,
\begin{equation}\eqlabel{eq:similarity-real-part}
\|f(hah^{-1})\|\leq2C\|\operatorname{Re} f(hah^{-1})\|.
\end{equation}
\end{lemma}
\begin{proof}
Note that $T(u^*)=0$ for every  $u\in \mathfrak{A}_0$. Then  $T(u+u^*)=u$ and
\begin{equation}\eqlabel{norm}
\|u\|\leq2C\|\operatorname{Re} u\|.
\end{equation}
We may assume   $\|a\|\leq1$. We first show $r_{\mathcal{M}}(a)\leq q\|a\|$ for $q=\tanh(\pi C/2)<1$.

For each \(w\in\mathbb D\), define a holomorphic function
\(f_w:\mathbb D\to\mathbb C\) by
\[
f_w(z)=i\log\left(\frac{1+wz}{1-wz}\right),
\]
where the branch of the logarithm is chosen so that
\(\log 1=0\). The function \(f_w\) is holomorphic in a
neighborhood of the closed unit disk, vanishes at the origin,
and satisfies
\[
|\operatorname{Re} f_w(z)|\leq \frac{\pi}{2},
\qquad |z|\leq 1.
\]
By the numerical range theorem for contractions
\cite[Theorem 9.5.4]{dav}, we have
\[
W(f_w(a))
\subseteq
\overline{\operatorname{co}}
\{f_w(z):|z|=1\}.
\]
Since
\[
|\operatorname{Re}f_w(z)|<\frac{\pi}{2},
\qquad |z|=1,
\]
it follows that
\begin{equation}\eqlabel{norm2}
-\frac{\pi}{2}I
\leq \operatorname{Re}f_w(a)
\leq \frac{\pi}{2}I.
\end{equation}
  On the other hand,
  \(f_w(0)=0\). It follows that    \(f_w(a)\in\mathfrak A_0\). Hence by \eqref{norm} and \eqref{norm2}, we have
  \[
\|f_w(a)\|\leq2C\|\operatorname{Re}(f_w(a)\|\leq \pi C.
\]
 Suppose that \(r (a)>0\), and choose
\(\lambda\in\sigma (a)\) such that
\(|\lambda|=r (a)\). For \(0<t<1\), take
\[
w=t\frac{\overline{\lambda}}{|\lambda|}.
\]
Then \(w\lambda=t|\lambda|\), and hence
\[
f_w(\lambda)
=i\log\frac{1+t|\lambda|}{1-t|\lambda|}.
\]
By the holomorphic spectral mapping theorem,
\(f_w(\lambda)\in\sigma (f_w(a))\). Consequently,
\[
\log\frac{1+t |\lambda|}
{1-t |\lambda|}
=|f_w(\lambda)|
\leq\|f_w(a)\|
\leq\pi C.
\]
Letting \(t\to 1\), we obtain
\[
r (a)=|\lambda|
\leq  \tanh\frac{\pi C}{2}=q<1.
\]
Applying this estimate to \(a/\|a\|\), when \(a\neq0\), gives
\[
r (a)\leq q\|a\|,
\qquad a\in\mathfrak A_0.
\]

We next show that every element of \(\mathfrak A_0\) has spectral radius zero. Fix \(t>r \). The series
\[
H_t=\sum_{k=0}^{\infty}
t^{-2k}(a^k)^*a^k
\]
converges in norm and defines a positive invertible element with \(H_t\geq I\). A direct computation gives
\[
a^*H_ta=t^2(H_t-I)\leq t^2H_t.
\]
By Lemma~\ref{lem:factorization}, we can write
\[
H_t=b^*b,
\qquad b,b^{-1}\in\mathfrak A.
\]
Set \(x=bab^{-1}\). Since \(\mathfrak A_0\) is a two-sided ideal in \(\mathfrak A\), we have \(x\in\mathfrak A_0\). Furthermore,
\[
\begin{aligned}
x^*x
&=b^{-*}a^*b^*ba b^{-1}
=b^{-*}a^*H_tab^{-1}
\leq t^2 b^{-*}Hb^{-1}
=t^2I.
\end{aligned}
\]
Thus \(\|x\|\leq t\) and
\[
r (a)
=r (x)
\leq q\|x\|
\leq qt.
\]
Letting \(t \to r (a)\) yields
\[
r (a)\leq q r (a).
\]
As \(q<1\), it follows that
\[
r (a)=0,
\qquad a\in\mathfrak A_0.
\]

Finally, suppose that \(h\) is an invertible element  in $\mathcal M$. By Lemma \ref{lem:factorization}, we have
\[
h^*h=b^*b,
\qquad b,b^{-1}\in\mathfrak A.
\]
Then \(v=hb^{-1}\) is unitary, and
\[
h=vb,\qquad h^{-1}=b^{-1}v^*.
\]
Consequently,
\[
hah^{-1}
=v(bab^{-1})v^*.
\]
Since \(bab^{-1}\in\mathfrak A_0\), the previously established real-part estimate on \(\mathfrak A_0\), applied to \(bab^{-1}\), gives the desired inequality \eqref{eq:similarity-real-part}.
 \end{proof}

Let $x,y\in\mathcal H$. We define $x\otimes y(\xi)=\langle \xi,y\rangle x,$ $ \forall \xi\in\mathcal H$. Then $x\otimes y$ is a rank one operator.
For an integer \(m\geq2\), let \(\{e_1,\ldots,e_m\}\) be the standard orthonormal basis of \(\mathbb C^m\), and define the operator \(S_m\) by
\[
S_m e_j=
\begin{cases}
e_{j+1},&1\leq j<m,\\
0,&j=m.
\end{cases}
\]
In terms of rank-one operators this is
\[
S_m=\sum_{j=1}^{m-1}e_{j+1}\otimes e_j.
\]
Recall
\(
H_m=\sum_{k=1}^m\frac1k
\).
   Set
\[
f_m(w)=\ii\sum_{k=1}^{m-1}\frac{w^k}{k}.
\]
Then
\begin{equation}\eqlabel{eq:shift-estimate}
\|f_m(S_m)\|\geq H_{m-1}-\frac{m-1}{m},
\qquad
\|\operatorname{Re}f_m(S_m)\|\leq\frac{\pi}{2}.
\end{equation}
For the first inequality, consider the unit vector
\[
\xi_m=\frac1{\sqrt m}(e_1+\cdots+e_m).
\]
A direct computation gives
\[
\big|\langle f_m(S_m)\xi_m,\xi_m\rangle\big|
=\frac1m\sum_{k=1}^{m-1}\frac{m-k}{k}
=H_{m-1}-\frac{m-1}{m}.
\]
The desired lower bound follows from
\(\|f_m(S_m)\|\geq|\langle f_m(S_m)\xi_m,\xi_m\rangle|\).

For the second inequality, the matrix entries of
\(\operatorname{Re}f_m(S_m)\) are
\[
\big(\operatorname{Re}f_m(S_m)\big)_{rs}
=
\begin{cases}
\dfrac{\ii}{2(r-s)},&r\ne s,\\[4pt]
0,&r=s.
\end{cases}
\]
This matrix is the compression of the multiplication operator by
\((\theta-\pi)/2\) on \(L^2(\mathbb T)\) to the subspace spanned by
the first \(m\) nonnegative Fourier modes. Since
\[
\left\|\frac{\theta-\pi}{2}\right\|_{L^\infty(0,2\pi)}
=\frac{\pi}{2},
\]
the second inequality follows.

More generally, let \(P_1,\ldots,P_m\) be mutually orthogonal nonzero projections and let \(V_{rs}\) be matrix units satisfying
\[
V_{rs}V_{pq}=\delta_{sp}V_{rq},
\qquad
V_{rs}^*=V_{sr},
\qquad 1\leq r,s,p,q\leq m,
\]
with \(V_{rr}=P_r\). Then the map
\[
e_r\otimes e_s\longmapsto V_{rs}
\]
extends to an isometric *-homomorphism from \(M_m(\mathbb C)\) onto the algebra generated by these matrix units. Consequently, the two estimates in \eqref{eq:shift-estimate} remain valid when \(S_m\) is replaced by
\[
\sum_{j=1}^{m-1}V_{j+1,j}.
\]
We will apply this observation on both the type I and the continuous summands.

\section{The type I summand}\label{sec:typeI}
In this section, we assume that \(\mathcal M\) is of type I. Fix \(C\) and \(m\) satisfying \eqref{eq:main-index}. We prove that \(\mathfrak A_0^m=0\).
\subsection{The case of separable predual}

Suppose first that
\[
\mathcal M=L^\infty(X,\mu)\overline\otimes \mathcal B(K),
\]
where \((X,\mu)\) is a standard probability space and \(K\) is a nonzero separable Hilbert space. By Proposition~\ref{prop:prelim}, we have \(Z(\mathcal M)\subseteq\mathfrak D\). Recall that \(T,\Phi\), and \(R\) are the normal \(L^\infty(X)\)-module maps introduced in Section~2. We can therefore represent these maps pointwise, as follows.
 \begin{lemma}\label{lem:fibre}
There exists a conull subset \(X_0\subseteq X\) such that, for every
\(\omega\in X_0\), there are bounded normal maps
\[
T_\omega,\Phi_\omega,R_\omega:
\mathcal B(K)\longrightarrow\mathcal B(K)
\]
satisfying
\begin{equation}\eqlabel{eq:type-i-fibre-formula}
(Fx)(\omega)=F_\omega(x(\omega))
\quad\text{for a.e. }\omega\in X,
\qquad F\in\{T,\Phi,R\},
\end{equation}
for every \(x\in\mathcal M\). Here the exceptional null set in
\eqref{eq:type-i-fibre-formula} may depend on \(x\).
Moreover, for every \(\omega\in X_0\),
\[
\mathcal B(K)=
\mathfrak A_{\omega,0}\oplus
\mathfrak D_\omega\oplus
\mathfrak A_{\omega,0}^*,
\qquad
\mathfrak A_\omega
=\mathfrak A_{\omega,0}\oplus\mathfrak D_\omega,
\]
where
\[
\mathfrak A_{\omega,0}=\operatorname{ran}T_\omega,\qquad
\mathfrak D_\omega=\operatorname{ran}\Phi_\omega,\qquad
\mathfrak A_\omega=\operatorname{ran}(T_\omega+\Phi_\omega).
\]
The algebra \(\mathfrak A_\omega\) is a \(\sigma\)-weakly closed
subdiagonal algebra of \(\mathcal B(K)\), with diagonal
\(\mathfrak D_\omega\) and faithful normal conditional expectation
\(\Phi_\omega\) onto \(\mathfrak D_\omega\). In addition,
\[
\|T_\omega\|\leq C.
\]
\end{lemma}

\begin{proof}We divide the proof into four steps.

\textbf{Step 1. Decomposition of normal module maps.}

The predual of \(\mathcal M\) is identified with
\(L^1(X,\mu;S_1(K))\), with the pairing
\[
\langle d,x\rangle
=\int_X\operatorname{Tr}(d(\omega)x(\omega))\,d\mu(\omega).
\]
Let \(F:\mathcal M\to\mathcal M\) be a bounded normal
\(L^\infty(X)\)-module map, and let
\(G:L^1(X,\mu;S_1(K))\to L^1(X,\mu;S_1(K))\)
be its preadjoint. Then \(G\) is also an
\(L^\infty(X)\)-module map.

Choose a countable dense
\(\mathbb Q+\ii\mathbb Q\)-vector subspace
\(V\subseteq S_1(K)\) consisting of finite-rank operators.
We regard each \(d\in V\) as a constant
\(S_1(K)\)-valued function on \(X\). For every measurable
set \(E\subseteq X\), the module property gives
\[
\begin{aligned}
\int_E\|G(d)(\omega)\|_1\,d\mu(\omega)
&=\|\chi_EG(d)\|_{L^1}
=\|G(\chi_Ed)\|_{L^1}\\
&\leq \|G\|\,\mu(E)\|d\|_1.
\end{aligned}
\]
It follows that
\[
\|G(d)(\omega)\|_1
\leq \|G\|\,\|d\|_1
\quad\text{for a.e. }\omega\in X.
\]

Since \(V\) is countable, we may discard a single null set so that,
for every \(\omega\) outside this set, the map
\[
d\longmapsto G(d)(\omega),\qquad d\in V,
\]
is additive and satisfies
\[
G(\alpha d)(\omega)=\alpha G(d)(\omega),
\qquad
\alpha\in\mathbb Q+\ii\mathbb Q,\quad d\in V,
\]
as well as
\[
\|G(d)(\omega)\|_1\leq\|G\|\,\|d\|_1,
\qquad d\in V.
\]
Thus, for each such \(\omega\), this map extends uniquely, by
continuity, to a bounded complex-linear map
\[
G_\omega:S_1(K)\longrightarrow S_1(K),
\qquad \|G_\omega\|\leq\|G\|.
\]

The module property first gives
\[
(Gd)(\omega)=G_\omega(d(\omega))
\]
for simple \(S_1(K)\)-valued functions \(d\). By approximation
by simple \(S_1(K)\)-valued functions and the uniform bound on
\(G_\omega\), the same formula holds for every
\(d\in L^1(X,\mu;S_1(K))\), almost everywhere.

Let
\[
F_\omega=G_\omega^*:
\mathcal B(K)\longrightarrow\mathcal B(K).
\]
Each \(F_\omega\) is normal and satisfies
\(\|F_\omega\|\leq\|F\|\). The duality pairing then yields
\[
(Fx)(\omega)=F_\omega(x(\omega))
\quad\text{for a.e. }\omega\in X,
\qquad x\in\mathcal M.
\]

Applying this construction to \(T,\Phi\), and \(R\), and taking
the union of the corresponding exceptional null sets, gives
the pointwise maps simultaneously on a conull subset
\(X_1\subseteq X\). The pointwise formula holds for each
\(x\in\mathcal M\), with an exceptional null set that may
depend on \(x\).

\textbf{Step 2. Algebraic identities for the pointwise maps.}

Write $B_r=\{x\in\mathcal B(K):\|x\|\leq r\}$. Since \(K\) is separable, we can choose a countable subset
\(\mathcal Q\subseteq\mathcal B(K)\), closed under adjoints and
containing \(I\), such that
\(\mathcal Q\cap B_r\) is
\(\sigma\)-weakly dense in \(B_r\) for every \(r>0\).

For each \(a\in\mathcal Q\), let \(\widehat a\in\mathcal M\)
denote the constant \(\mathcal B(K)\)-valued function
\[
\widehat a(\omega)=a,\qquad \omega\in X.
\]
Write \(P=T+\Phi\) and \(P_\omega=T_\omega+\Phi_\omega\).
We apply the projection identities, including pairwise
annihilation, and the identities
\[
T+\Phi+R=\operatorname{id}_{\mathcal M},\qquad
R(x)=T(x^*)^*,\qquad
\Phi(x^*)=\Phi(x)^*,\qquad
\Phi(I)=I,
\]
to the constant functions \(\widehat a\), \(a\in\mathcal Q\).
We also apply
\begin{equation}\eqlabel{add1}
P(P(x)P(y))=P(x)P(y),
\qquad
\Phi(P(x)P(y))=\Phi(P(x))\Phi(P(y))
\end{equation}
with \(x=\widehat a\), \(y=\widehat b\), and
\begin{equation}\eqlabel{add2}
\Phi(\Phi(x)y\Phi(z))
=\Phi(x)\Phi(y)\Phi(z)
\end{equation}
with \(x=\widehat a\), \(y=\widehat b\), \(z=\widehat c\),
where \(a,b,c\in\mathcal Q\).

By the pointwise formulas established in Step 1, these identities
yield the corresponding identities for
\(T_\omega,\Phi_\omega,R_\omega\), and \(P_\omega\), evaluated
at \(a,b,c\), respectively, for almost every \(\omega\in X\).
Since \(\mathcal Q\) is countable, we may choose a conull subset
\(X_2\subseteq X_1\) such that all these identities hold
simultaneously for every \(a,b,c\in\mathcal Q\) and every
\(\omega\in X_2\).

For each \(r>0\), the set
\(\mathcal Q\cap B_r\) is
\(\sigma\)-weakly dense in \(B_r\). Hence, using
the normality of the pointwise maps and the separate
\(\sigma\)-weak continuity of multiplication on bounded sets,
we can extend each identity, one variable at a time, from
\(\mathcal Q\) to all of \(\mathcal B(K)\). In each such
extension, the approximating elements can be chosen in a
fixed bounded ball, so that the required separate
\(\sigma\)-weak continuity applies. Thus all the corresponding
algebraic identities hold for the pointwise maps at every
\(\omega\in X_2\).

\textbf{Step 3. Positivity and the subdiagonal structure.}

We next shrink \(X_2\), if necessary, so that
\(\Phi_\omega\) is positive.
For each positive finite-rank operator \(q\in\mathcal B(K)\),
let \(\widehat q\in\mathcal M\) be the constant function
\(\widehat q(\omega)=q\). Since \(\widehat q\geq0\) and
\(\Phi\) is positive, we have \(\Phi(\widehat q)\geq0\).
On the other hand, the pointwise formula gives
\[
\Phi(\widehat q)(\omega)=\Phi_\omega(q)
\quad\text{for a.e. }\omega\in X.
\]
Consequently,
\[
\Phi_\omega(q)\geq0
\quad\text{for a.e. }\omega\in X.
\]

Fix an orthonormal basis $(\xi_k)$ of $K$. Let $\mathcal Q_+$ consist
of all $v^*v$ with $v$ a finite
$(\mathbb Q+\ii\mathbb Q)$-linear combination of the matrix units
$\xi_r\otimes\xi_s$. This set is countable. Thus we may discard one
null set so that $\Phi_\omega(q)\geq0$ for every $q\in\mathcal Q_+$.

For $x\in\mathcal B(K)_+$, let $p_n$ project onto the first $n$
basis vectors (and take $p_n=I$ once they span $K$). Then
$p_nxp_n\to x$ strongly. In $p_n\mathcal B(K)p_n$, approximate
$(p_nxp_n)^{1/2}$ in norm by rational complex matrices. It follows
that $p_nxp_n$ is a norm limit of elements of $\mathcal Q_+$.
Hence $\Phi_\omega(p_nxp_n)\geq0$. The sequence $(p_nxp_n)$ is
bounded, so it also converges $\sigma$-weakly to $x$. Normality of
$\Phi_\omega$ and $\sigma$-weak closedness of the positive cone give
$\Phi_\omega(x)\geq0$.

Let \(X_3\subseteq X_2\) be the resulting conull set. For every
\(\omega\in X_3\), define
\[
\mathfrak A_{\omega,0}=\operatorname{ran}T_\omega,\qquad
\mathfrak D_\omega=\operatorname{ran}\Phi_\omega,\qquad
\mathfrak A_\omega=\operatorname{ran}P_\omega.
\]
The projection identities imply that these ranges are
\(\sigma\)-weakly closed. The adjoint identities give
\[
\operatorname{ran}R_\omega
=\mathfrak A_{\omega,0}^*,
\qquad
\mathfrak D_\omega^*=\mathfrak D_\omega.
\]
Consequently,
\[
\mathcal B(K)=
\mathfrak A_{\omega,0}\oplus
\mathfrak D_\omega\oplus
\mathfrak A_{\omega,0}^*,
\qquad
\mathfrak A_\omega
=\mathfrak A_{\omega,0}\oplus\mathfrak D_\omega.
\]
In particular,
\[
\mathfrak A_\omega\cap\mathfrak A_\omega^*
=\mathfrak D_\omega.
\]

Identity~\eqref{add1} shows that \(\mathfrak A_\omega\) is a
unital algebra and that
\[
\Phi_\omega(AB)=\Phi_\omega(A)\Phi_\omega(B),
\qquad A,B\in\mathfrak A_\omega.
\]
It also shows that \(\mathfrak D_\omega\) is an algebra. Indeed,
if \(D_1,D_2\in\mathfrak D_\omega\), then
\(D_1,D_2\in\mathfrak A_\omega\), and
\[
\Phi_\omega(D_1D_2)=D_1D_2.
\]
Thus \(\mathfrak D_\omega\) is a von Neumann algebra.

Identity~\eqref{add2} gives
\[
\Phi_\omega(D_1YD_2)
=D_1\Phi_\omega(Y)D_2,
\qquad
D_1,D_2\in\mathfrak D_\omega,\quad
Y\in\mathcal B(K).
\]
Together with positivity, unitality, and the fact that
\(\Phi_\omega\) fixes its range, this proves that
\(\Phi_\omega\) is a normal conditional expectation from
\(\mathcal B(K)\) onto \(\mathfrak D_\omega\). It is
multiplicative on \(\mathfrak A_\omega\). Finally,
\[
\mathfrak A_\omega+\mathfrak A_\omega^*
=\mathcal B(K).
\]
Faithfulness of the expectation is verified next.

\textbf{Step 4. Faithfulness and the pointwise description.}

Choose a faithful normal state \(\nu\) on \(\mathcal M\), and put
\(\rho=\nu\circ\Phi\). Since \(\Phi\) is a faithful normal
conditional expectation, \(\rho\) is a faithful normal state.
Moreover, \(\rho\circ\Phi=\rho\). Let
\(h\in L^1(X,\mu;S_1(K))_+\) be the density of \(\rho\).

 For each \(\omega\), let \(q(\omega)\) be the spectral
projection of \(h(\omega)\) corresponding to the set \(\{0\}\).
Since \(h\) is a measurable positive operator-valued function,
the spectral projections
\[
q(\omega)=E_{\{0\}}(h(\omega))
\]
form a measurable operator-valued function. Thus
\(q\in\mathcal M\) is a projection.
  Since \(h(\omega)q(\omega)=0\),
we have
\[
\rho(q)=\int_X\operatorname{Tr}(h(\omega)q(\omega))
\,d\mu(\omega)=0.
\]
Faithfulness of \(\rho\) implies that \(q=0\), that is,
\(q(\omega)=0\) for almost every \(\omega\). Hence
\(h(\omega)\) has full support for almost every \(\omega\).

Since \(\rho\circ\Phi=\rho\), the preadjoint satisfies
\(\Phi_*h=h\). The pointwise preadjoint formula therefore gives
\[
(\Phi_\omega)_*(h(\omega))=h(\omega)
\quad\text{for a.e. }\omega\in X.
\]
We may further shrink \(X_3\) to a conull subset \(X_0\)
so that this identity and the full-support property of
\(h(\omega)\) hold for every \(\omega\in X_0\).

If \(x\in\mathcal B(K)_+\) and \(\Phi_\omega(x)=0\), then
\[
\begin{aligned}
\operatorname{Tr}(h(\omega)x)
&=\operatorname{Tr}((\Phi_\omega)_*(h(\omega))x)\\
&=\operatorname{Tr}(h(\omega)\Phi_\omega(x))
=0.
\end{aligned}
\]
As \(h(\omega)\) has full support and \(x\geq0\), this implies
\(x=0\). Thus \(\Phi_\omega\) is faithful for every
\(\omega\in X_0\).

Finally, the construction of \(T_\omega\) from the preadjoint
of \(T\) gives
\[
\|T_\omega\|\leq\|T\|\leq C.
\]
Therefore all the structural identities, positivity, and
faithfulness hold on the same conull set \(X_0\).

Since \(\mathfrak A=\operatorname{ran}P\), the pointwise formula
for \(P\) gives
\[
\mathfrak A
=\{x\in\mathcal M:
x(\omega)\in\mathfrak A_\omega
\text{ for a.e. }\omega\in X\}.
\]
Indeed, \(x\in\operatorname{ran}P\) if and only if \(P(x)=x\),
which, by the pointwise formula, is equivalent to
\(P_\omega(x(\omega))=x(\omega)\) for almost every \(\omega\).
The same argument applied to \(\Phi\) and \(T\) gives
\[
\mathfrak D
=\{x\in\mathcal M:
x(\omega)\in\mathfrak D_\omega
\text{ for a.e. }\omega\in X\},
\]
and
\[
\mathfrak A_0
=\{x\in\mathcal M:
x(\omega)\in\mathfrak A_{\omega,0}
\text{ for a.e. }\omega\in X\}.
\]
Thus the decomposition of \(\mathcal M\) restricts to the
corresponding pointwise decompositions of these subspaces.
\end{proof}
\begin{proposition}\label{prop:fibre-bound}
If \(\mathcal{M}\) is of type I with separable predual, then
\(
\mathfrak{A}_0^m=\{0\}.
\)
\end{proposition}

\begin{proof}
By the type I structure theorem (see
\cite[Chapter~V]{Tak}), \(\mathcal{M}\) is a countable
central direct sum of von Neumann algebras of the form
\[
L^\infty(X,\mu)\overline\otimes\mathcal B(K),
\]
where \(K\) is a nonzero separable Hilbert space.
By Proposition~\ref{prop:prelim}, the hypotheses of
Lemma~\ref{lem:fibre}, as well as the same bound
\(\|T\|\leq C\), hold on each summand. It therefore suffices
to prove the assertion when \(\mathcal{M}\) has this form.

Fix \(\omega\) in the conull set provided by
Lemma~\ref{lem:fibre}. By
\cite[Theorem~3.1]{JOS},
\(\mathfrak A_\omega\) is an atomic nest algebra in
\(\mathcal B(K)\). In particular, there is an orthogonal
decomposition
\[
K=\bigoplus_{j\in J}K_j
\]
into nonzero closed subspaces, ordered so that every operator
in \(\mathfrak A_\omega\) has the corresponding triangular
matrix form. Its diagonal algebra is
\[
\mathfrak D_\omega
=\left\{\bigoplus_{j\in J}D_j:
D_j\in\mathcal B(K_j),\ \sup_j\|D_j\|<\infty\right\}.
\]
Since \(\Phi_\omega\) fixes \(\mathfrak D_\omega\) and is a
\(\mathfrak D_\omega\)-bimodule map, it fixes each diagonal
block and vanishes on every off-diagonal block. Consequently,
\(\mathfrak A_{\omega,0}\) consists precisely of the operators
in \(\mathfrak A_\omega\) whose diagonal blocks are zero.

Suppose that the decomposition has at least \(m+1\) nonzero
summands. Select $m+1$ distinct atoms and number them in reverse
nest order. Choose a unit vector $e_j$ from the $j$th selected atom.
Then
\[
 S_{m+1}=\sum_{j=1}^{m}e_{j+1}\otimes e_j
\]
belongs to $\mathfrak A_{\omega,0}$. On the span of these vectors it
is the lower shift, and it vanishes on the orthogonal complement.

Since \(T_\omega\) is the identity on
\(\mathfrak A_{\omega,0}\) and vanishes on
\(\mathfrak A_{\omega,0}^*\), for the polynomial
\(f_{m+1}\) appearing in \eqref{eq:shift-estimate} we have
\[
T_\omega\bigl(2\operatorname{Re}
 f_{m+1}(S_{m+1})\bigr)
=f_{m+1}(S_{m+1}).
\]
It follows that
\[
\|f_{m+1}(S_{m+1})\|
\leq 2C\,
\|\operatorname{Re}f_{m+1}(S_{m+1})\|.
\]
By \eqref{eq:shift-estimate}, this contradicts
\eqref{eq:main-index}. Hence the decomposition of \(K\)
has at most \(m\) nonzero summands.

It follows that the product of any \(m\) elements of
\(\mathfrak A_{\omega,0}\) is zero. Indeed, each such element
has zero diagonal blocks and is triangular with respect to
the above decomposition. A product of \(m\) such operators
can have nonzero matrix blocks only at least \(m\) steps
strictly below the diagonal, which is impossible when there
are at most \(m\) summands. Thus
\[
a_1\cdots a_m=0,
\qquad
a_1,\ldots,a_m\in\mathfrak A_{\omega,0}.
\]

Now let \(a_1,\ldots,a_m\in\mathfrak A_0\). By
Lemma~\ref{lem:fibre}, for almost every \(\omega\),
\[
a_j(\omega)\in\mathfrak A_{\omega,0},
\qquad 1\leq j\leq m.
\]
Since the tuple is finite, these inclusions hold simultaneously
outside a single null set. Therefore
\[
(a_1\cdots a_m)(\omega)
=a_1(\omega)\cdots a_m(\omega)=0
\quad\text{for a.e. }\omega\in X.
\]
Hence \(a_1\cdots a_m=0\). This proves
\(\mathfrak A_0^m=\{0\}\) on each homogeneous summand.
Since the exponent \(m\) is independent of the summand, the
same conclusion holds on \(\mathcal M\).
\end{proof}
\subsection{The general type I case}

We now remove the separability assumption and prove the
result for arbitrary type I von Neumann algebras.

\begin{proposition}\label{prop:type-i}
For any type I von Neumann algebra \(\mathcal{M}\) satisfying
the standing assumptions, \(\mathfrak{A}_0^m=\{0\}\) whenever
\eqref{eq:main-index} holds.
\end{proposition}

\begin{proof}
We first reduce the problem to \(\sigma\)-finite type I
von Neumann algebras. For each normal state \(\psi\) on
\(\mathfrak D\), let \(p_\psi=s(\psi)\in\mathfrak D\)
be its support projection. Since \(\Phi\) is faithful and
\(\mathfrak D\)-bimodular, the restriction of
\(\psi\circ\Phi\) to \(p_\psi\mathcal M p_\psi\) is faithful.
Indeed, if \(x\in p_\psi\mathcal M p_\psi\) is positive and
\(\psi(\Phi(x))=0\), then
\(\Phi(x)=p_\psi\Phi(x)p_\psi\) and the faithfulness of
\(\psi\) on \(p_\psi\mathfrak Dp_\psi\) gives
\(\Phi(x)=0\). The faithfulness of \(\Phi\) then gives \(x=0\).

For every finite nonempty family
\(F=\{\psi_1,\ldots,\psi_n\}\) of normal states on
\(\mathfrak D\), define
\[
\psi_F=\frac1n\sum_{j=1}^n\psi_j,
\qquad
p_F=\bigvee_{j=1}^n s(\psi_j).
\]
Then \(\psi_F\) is a normal state and
\[
s(\psi_F)=p_F.
\]
Indeed, \(\psi_F(p_F)=1\), so
\(s(\psi_F)\leq p_F\). Conversely,
\[
0=\psi_F(I-s(\psi_F))
=\frac1n\sum_{j=1}^n
\psi_j(I-s(\psi_F)).
\]
Since each term is nonnegative, every term must vanish.
It follows that
\(s(\psi_j)\leq s(\psi_F)\) for all \(j\), and hence
\(p_F\leq s(\psi_F)\).
Its composition with \(\Phi\) therefore gives a faithful
normal state on \(p_F\mathcal M p_F\). The net \(p_F\),
directed by inclusion of finite families, increases strongly
to \(I\). By Proposition~\ref{prop:prelim}, the algebras
\(p_F\mathcal M p_F\) inherit the standing assumptions and
the same bound on the analytic coordinate. They are also type I, since every algebra of the form
\(p\mathcal M p\), where \(p\) is a projection in a type I
von Neumann algebra \(\mathcal M\), is again type I.
Thus it suffices first to prove the assertion for
\(\sigma\)-finite type I algebras.

Assume henceforth that \(\mathcal M\) is \(\sigma\)-finite.
Let \(x_1,\ldots,x_m\in\mathfrak A_0\). We shall construct
a type I von Neumann subalgebra \(N\subseteq\mathcal M\)
with separable predual, containing all the \(x_j\), and
invariant under the maps \(T,\Phi\), and \(R\).

By the structure theorem, \(\mathcal M\) is a countable
central direct sum of homogeneous type I von Neumann algebras
of the form
\[
\mathcal M
=\bigoplus_{\alpha\in\Lambda}
Z_\alpha\overline\otimes\mathcal B(K_\alpha),
\]
where each \(Z_\alpha\) is an abelian von Neumann algebra
and each \(K_\alpha\) is separable. Since
\(Z(\mathcal M)\subseteq\mathfrak D\), the central
projections corresponding to these summands belong to
\(\mathfrak D\). By the bimodularity of \(T,\Phi\), and \(R\),
each of these maps leaves every homogeneous summand
invariant. It therefore suffices to consider one homogeneous
summand. Thus we may assume that
\[
\mathcal M=Z\overline\otimes\mathcal B(K),
\]
where \(Z\) is an abelian von Neumann algebra and \(K\)
is a separable Hilbert space.
Fix an orthonormal basis $(\xi_r)_{r\in\Lambda_0}$ of $K$,
where $\Lambda_0=\{1,\ldots,n\}$ for some $n\geq1$ or
$\Lambda_0=\mathbb N$. The
operators
\[
 e_{rs}=I\otimes(\xi_r\otimes\xi_s),\qquad r,s\in\Lambda_0,
\]
form a full system of matrix units in $\mathcal M$.

Starting with the countable set consisting of
\(I,x_1,\ldots,x_m\), their adjoints, and all the matrix
units \(e_{rs}\), we repeatedly adjoin the images under
\(T\) and \(\Phi\) of all rational complex \(*\)-polynomials
in the elements already obtained, together with their
adjoints. The resulting set is countable. Let \(B\) be the
norm-closed \(C^*\)-algebra generated by this set, and put
\[
N=W^*(B)\subseteq\mathcal M.
\]

By construction and boundedness, \(B\) is invariant under
\(T\) and \(\Phi\). The identity
\(R(x)=T(x^*)^*\) gives invariance under \(R\) as well.
By Kaplansky's density theorem and normality of these maps,
\(N\) is also invariant under \(T,\Phi\), and \(R\).

Consequently, the restrictions of these maps to \(N\)
give the same direct decomposition as on \(\mathcal M\).
In particular, putting
\[
\mathfrak A_N=\mathfrak A\cap N,\qquad
\mathfrak D_N=\mathfrak D\cap N,\qquad
\mathfrak A_{0,N}=\mathfrak A_0\cap N,
\]
we see that \(\mathfrak A_N\) is a subdiagonal algebra
of \(N\), with diagonal \(\mathfrak D_N\) and faithful
normal conditional expectation given by the restriction
of \(\Phi\). The restriction of \(T\) has norm at most \(C\).

We next show that \(N\) is type I. Let \(e_{rs}\)
denote the chosen matrix units, and put
\[
e=e_{11}.
\]
Since \(e_{rs}\in N\) for all \(r,s\), the projection \(e\)
belongs to \(N\). Moreover,
\[
e\mathcal M e
=\bigl(I\otimes(\xi_1\otimes\xi_1)\bigr)
  (Z\overline\otimes\mathcal B(K))
  \bigl(I\otimes(\xi_1\otimes\xi_1)\bigr)
\cong Z,
\]
which is abelian. Hence \(eNe\) is abelian.

We claim that \(e\) has central support \(I\).
Indeed, let \(z\) be a central projection in \(N\)
such that \(ze=0\). Since \(z\) commutes with all
the matrix units in \(N\), we have
\[
ze_{rr}
=z e_{r1}e_{11}e_{1r}=0
\]
for every \(r\). Since
\[
\sum_r e_{rr}=I
\]
in the strong operator topology, it follows that
\(z=0\). Thus \(e\) is an abelian projection with
central support \(I\), and consequently \(N\) is
type I.
Finally, \(N\) has separable predual. Indeed, a faithful
normal state of \(\mathcal M\) restricts to a faithful
normal state on \(N\). The GNS Hilbert space of this
restricted state is separable: the norm-separable algebra
\(B\) is strongly dense in \(N\) on bounded sets, so the
GNS space is the closure of the image of \(B\) applied to
the cyclic vector, and is therefore separable.

We may now apply Proposition~\ref{prop:fibre-bound} to \(N\).
It follows that
\[
x_1\cdots x_m=0.
\]

It remains to return to the original algebra. Let
\(a_1,\ldots,a_m\in\mathfrak A_0\) be arbitrary. For each
finite nonempty family \(F\) of normal states on
\(\mathfrak D\), apply the preceding argument to the
\(\sigma\)-finite type I algebra \(p_F\mathcal M p_F\) and
the elements
\[
x_j=p_Fa_jp_F,\qquad 1\leq j\leq m.
\]
These elements belong to the corresponding analytic
subspace by the bimodule property of \(T\). We obtain
\[
(p_Fa_1p_F)\cdots(p_Fa_mp_F)=0.
\]
Since \(p_F\to I\) strongly and the operators \(a_j\) are
bounded, the products on the left converge strongly to
\(a_1\cdots a_m\). Hence
\[
a_1\cdots a_m=0.
\]
As \(a_1,\ldots,a_m\) were arbitrary, this proves
\(\mathfrak A_0^m=\{0\}\).
\end{proof}

\section{The type II and type III summands}\label{sec:continuous}
We treat these two types together: their common property is the absence of a nonzero type I central summand.
\begin{lemma}\label{lem:gram}
 Assume  \(\mathcal{M}\) is  a     von Neumann algebra whose type I central summand is zero. Let \(a\in \mathcal{M}\) be quasinilpotent  and let \(n\geq2\) satisfy \(a^{n-1}\neq0\). Put \(a^0=I\).  Then for every real \(K>0\), there exist a nonzero projection \(p\in \mathcal{M}\) and a real \(\gamma>0\) such that, in the \(C^*\)-algebra \(M_n(p\mathcal{M}p)\) with identity \(e=\operatorname{diag}(p,\ldots,p)\),
\begin{equation}\eqlabel{eq:gram-tail}
G_p=[p(a^r)^*a^sp]_{r,s=0}^{n-1}\geq\gamma e,
\qquad
\frac{\|a^np\|^2}{\gamma}<\frac1K.
\end{equation}
\end{lemma}
\begin{proof}
We first establish an auxiliary state assertion. Let \(A\) be any nonzero unital complex \(C^*\)-algebra, let \(a\in A\) be quasinilpotent, and suppose \(n\geq2\) and \(a^{n-1}\neq0\). For every \(L>0\), there is a state \(\psi\in S(A)\) such that
\begin{equation}\eqlabel{eq:gram-state}
G_\psi-Lt_\psi I>0,
\qquad
(G_\psi)_{rs}=\psi((a^r)^*a^s),
\qquad
t_\psi=\psi((a^n)^*a^n).
\end{equation}
Represent $A$ faithfully and unitally on a Hilbert space $\mathcal H$.
The state space  $S(A)$ of $A$  is nonempty,  weak$^*$ compact, and convex.   Its affine image
\begin{equation*}
\mathcal C=\{G_\psi-Lt_\psi I:\psi\in S(A)\}
\end{equation*}
is a compact convex subset of the real vector space of Hermitian \(n\times n\) matrices. Suppose it is disjoint from the open cone of positive-definite matrices. Finite-dimensional separation gives a nonzero Hermitian matrix \(H\) and \(\alpha\in\mathbb R\) such that
\begin{equation*}
\operatorname{Tr}(HF)\leq\alpha\leq\operatorname{Tr}(HQ)
\qquad(F\in\mathcal C,\ Q>0),
\end{equation*}
 where $\operatorname{Tr}$ denotes the usual trace on $M_n(\mathbb C)$. Scaling \(Q\) by every positive scalar shows that \(\operatorname{Tr}(HQ)\geq0\) for every \(Q>0\), and that \(\alpha\leq0\). Taking \(Q=v\otimes v+\varepsilon I\) and letting
\(\varepsilon \to 0\), we obtain \(H\geq0\).
Since \(H\neq0\), we may normalize it so that
\(\operatorname{Tr}H=1\).
Consequently,
\begin{equation*}
\operatorname{Tr}(HG_\psi)\leq Lt_\psi
\qquad(\psi\in S(A)).
\end{equation*}

By the spectral decomposition of \(H\), we can write
\[
H=\sum_r v_r\otimes v_r,
\]
where the \(v_r\)'s are mutually orthogonal nonzero vectors.  Write $v_r=((v_r)_0,\ldots,(v_r)_{n-1})$ and define
\begin{equation*}
P_r(z)=\sum_{j=0}^{n-1}(v_r)_jz^j.
\end{equation*}
   Then
\begin{align*}
&\ \ \ \ \operatorname{Tr}(HG_\psi)
=\sum_r \langle G_\psi v_r, v_r\rangle\\
&=\sum_r\left(\sum_k\left(\sum_j\psi((a^*)^ka^j)(v_r)_j\right)\overline{(v_r)_k}      \right)\\
&= \sum_r  \sum_{k,j}\overline{(v_r)_k}\psi((a^*)^ka^j)(v_r)_j \\
&=\sum_r  \sum_{k,j}\psi(\overline{(v_r)_k} (a^*)^k(v_r)_ja^j) \\
&=\sum_r \psi\left( \sum_{k,j}\overline{(v_r)_k} (a^*)^k(v_r)_ja^j\right) \\
&=\sum_r \psi\left(\left( \sum_{k}\overline{(v_r)_k} (a^*)^k\right)\left(\sum_j (v_r)_ja^j\right)\right) \\
&=\psi\left(\sum_r P_r(a)^*P_r(a)\right).
\end{align*}
Since all states detect \(C^*\)-order, it follows that
\begin{equation}\eqlabel{poly1}
\sum_r P_r(a)^*P_r(a)\leq L(a^n)^*a^n.
\end{equation}
Choose a nonzero polynomial \(P=P_r\). Its degree is at most
\(n-1\), so we can write
\begin{equation*}
P(z)=z^\ell g(z),\qquad
0\leq\ell\leq n-1,\qquad g(0)\neq0.
\end{equation*}
 Since
\(\sigma_A(a)=\{0\}\),  it follows that  \(g(a)\) is invertible
in \(A\).
   Apply \eqref{poly1} to $g(a)^{-1}\eta$ for $\eta\in\mathcal H$. Since $a$ and $g(a)^{-1}$ commute, we obtain
\begin{equation*}
\|a^\ell\eta\|\leq D_0\|a^n\eta\|,
\qquad
D_0=\sqrt L\,\|g(a)^{-1}\|>0.
\end{equation*}
The closed subspace \( \overline{\operatorname{ran}a^\ell}\) is nonzero, because \(a^{n-1}\neq0\), and is invariant under \(a\). Put \(d_0=n-\ell\geq1\). The inequality, first on \(\operatorname{ran}a^\ell\) and then on its closure, implies
\begin{equation*}
\|a^{d_0}y\|\geq D_0^{-1}\|y\|
\qquad(y\in  \overline{\operatorname{ran}a^\ell}   ).
\end{equation*}
Iteration on a unit vector in \(\overline{\operatorname{ran}a^\ell}\) yields
\begin{equation*}
\|a^{kd_0}\|\geq D_0^{-k}
\qquad(k\geq1).
\end{equation*}
This contradicts the spectral-radius formula in the original algebra \(A\), since \(r_A(a)=0\).  Thus \eqref{eq:gram-state} holds.

We now return to the given von Neumann algebra \(\mathcal{M}\). Put
\begin{equation*}
d=(a^{n-1})^*a^{n-1}\neq0.
\end{equation*}
  Let \(\psi\) be a character of the commutative \(C^*\)-algebra \(C^*(I,d)\) such that
\(
\psi(d)=\|d\|.
\)
By the pure-state extension theorem, \(\psi\) admits a pure-state extension to \(\mathcal M\), which we also denote by \(\psi\). Its GNS representation \(\rho:\mathcal{M}\to B(H_\rho)\) is irreducible by purity, and
\begin{equation*}
\langle\rho(d)\Omega_\psi,\Omega_\psi\rangle
=\psi(d)=\|d\|>0.
\end{equation*}
Hence \(b=\rho(a)\) satisfies \(b^{n-1}\neq0\). The unital \(C^*\)-image \(B=\rho(\mathcal{M})\) is norm closed and isometrically isomorphic to \(\mathcal{M}/\ker\rho\). It acts faithfully and irreducibly on \(H_\rho\).

Since \(\|b^k\|\leq\|a^k\|\), the spectral-radius formula gives \(r_B(b)=0\). Equivalently, the images of the original resolvent give \(\sigma_B(b)\subseteq\sigma_{\mathcal{M}}(a)\).

By \cite[Proposition~3.4]{TV},
\(\mathcal M\) is nowhere scattered because its type I
central summand is zero. By
\cite[Theorem~3.1(6)]{TV},
\(\mathcal M\) has no nonzero irreducible GCR
representation.  Consequently,
\[
B\cap\mathcal K(H_\rho)=\{0\}.
\]
  Since \(\rho\) is
irreducible, \(B\) acts irreducibly on \(H_\rho\).
Therefore, Brown's version of Glimm's theorem
\cite[Theorem~1.4]{Brown} applies and shows that
the pure states of \(B\) are weak\(^*\) dense in
the state space \(S(B)\).

Apply \eqref{eq:gram-state} in \(B\) to \(b\), with \(L=4K\). There is a state \(\eta\) such that
\begin{equation*}
G_\eta-4Kt_\eta I>0.
\end{equation*}

Strict positive definiteness is open in the
finite-dimensional space of Hermitian matrices.
Moreover, each entry of \(G_\omega\) and the scalar
\(t_\omega\) is the evaluation of \(\omega\) at a
fixed element of \(B\). Hence
\[
\{\omega\in S(B):
G_\omega-4Kt_\omega I>0\}
\]
is a nonempty relatively  weak$^*$ open
subset of \(S(B)\). It follows  from the
 pure-state density  that there exists  a pure state \(\eta_0\) in this  set.

Set \(\varphi=\eta_0\circ\rho\).  Then $\varphi$ is a pure  state of   \(\mathcal{M}\). Indeed, suppose
\begin{equation*}
\varphi=s\varphi_1+(1-s)\varphi_2,\qquad 0<s<1,
\end{equation*}
is a convex decomposition into states. Each \(\varphi_j\) vanishes on every positive element of \(\ker\rho\), because \(\varphi\) does.  This implies that  each \(\varphi_j\) annihilates \(\ker\rho\). They therefore factor to states on \(B\). Purity of \(\eta_0\) makes both factored states equal to \(\eta_0\), so \(\varphi_1=\varphi_2=\varphi\).

Since \(b=\rho(a)\) and \(\varphi=\eta_0\circ\rho\),
the corresponding Gram matrices and scalar values agree:
\[
G_\varphi=G_{\eta_0},
\qquad
\varphi((a^n)^*a^n)
=\eta_0((b^n)^*b^n).
\]
Write \(G=G_\varphi\), \(t=\varphi((a^n)^*a^n)\),
and let \(\lambda>0\) be the least eigenvalue of \(G\).
The strict positive definiteness obtained above then gives
\begin{equation}\eqlabel{eq:gram-strict-margin}
\lambda>4Kt,\qquad t\geq0.
\end{equation}
By \cite[Proposition 2.2]
{AAP}, every pure state
\(\varphi\) admits a positive norm-one excising net.
More precisely, there exists a net
\((x_\alpha)\) of positive contractions of norm one
such that
\[
\|x_\alpha x x_\alpha
-\varphi(x)x_\alpha^2\|\longrightarrow0,
\qquad x\in\mathcal M.
\]
Putting \(h_\alpha=x_\alpha^2\), we obtain
\[
h_\alpha\geq0,\qquad \|h_\alpha\|=1,
\]
and
\[
\|h_\alpha^{1/2}xh_\alpha^{1/2}
-\varphi(x)h_\alpha\|\longrightarrow0,
\qquad x\in\mathcal M.
\]

Since \(\mathcal M\) has real rank zero, every selfadjoint
element of \(\mathcal M\) can be approximated in norm by
selfadjoint elements with finite spectrum. By
\cite[Lemma~2.3]{Brown}, the pure state \(\varphi\)
can therefore be excised by nonzero projections in
\(\mathcal M\). To see why the projections can be chosen
nonzero, start with a positive norm-one excisor and
approximate it by a positive finite-spectrum element. Denote its
norm-one normalization by $h$. By the
norm continuity of the square-root functional calculus,
the excision estimates for any prescribed finite set are
preserved when the approximation is sufficiently close.
The spectral projection \(p\) corresponding to the
largest eigenvalue \(1\) of \(h\) is nonzero. Since
\(h^{1/2}p=p\), we have
\[
\|pxp-\varphi(x)p\|
\leq
\|h^{1/2}xh^{1/2}-\varphi(x)h\|.
\]
Thus the excision can be achieved by nonzero projections.

Consider the finite set
\begin{equation*}
F=\{(a^r)^*a^s:0\leq r,s<n\}
\cup\{(a^n)^*a^n\},
\end{equation*}
and choose \(\delta>0\) such that
\begin{equation*}
\delta<\min\left\{\frac{\lambda}{2n},
\frac{\lambda}{4K}\right\}.
\end{equation*}
By the projection excision property, there exists a
single nonzero projection \(p\in\mathcal M\) such that
\begin{equation*}
\|pxp-\varphi(x)p\|<\delta,
\qquad x\in F.
\end{equation*}
In particular, the same projection \(p\) satisfies the
required estimates for all Gram matrix entries
\((a^r)^*a^s\), \(0\leq r,s<n\), and for
\((a^n)^*a^n\).

Let
\[
G_p=\big[p(a^r)^*a^sp\big]_{r,s=0}^{n-1}
\in M_n(p\mathcal M p),
\qquad
e=\operatorname{diag}(p,\ldots,p).
\]
By the choice of \(p\), each entry of
\(G_p-G\otimes p\) has norm less than \(\delta\).
Consequently,
\[
\|G_p-G\otimes p\|\leq n\delta.
\]
Indeed, in a faithful representation on $H$, for
\(\xi=(\xi_0,\ldots,\xi_{n-1})\in(pH)^n\),
the Cauchy--Schwarz inequality gives
\[
\begin{aligned}
&\left|
\left\langle
(G_p-G\otimes p)\xi,\xi
\right\rangle
\right|\\
&\quad\leq
\delta\left(\sum_{j=0}^{n-1}\|\xi_j\|\right)^2
\leq n\delta\sum_{j=0}^{n-1}\|\xi_j\|^2.
\end{aligned}
\]
It follows that
\[
G_p\geq(\lambda-n\delta)e
>\frac{\lambda}{2}e.
\]
Put \(\gamma=\lambda/2\). For \(x=(a^n)^*a^n\), the choice of \(p\) gives
\[
\begin{aligned}
\|a^np\|^2
&=\|p(a^n)^*a^np\|=\|p(a^n)^*a^np-\varphi((a^n)^*a^n)p+\varphi((a^n)^*a^n)p\|\\
&\leq \|p(a^n)^*a^np-\varphi((a^n)^*a^n)p\|+\|\varphi((a^n)^*a^n)p\|\\
&\leq \varphi((a^n)^*a^n)+\delta\\
&=t+\delta\\
&<\frac{\lambda}{4K}+\frac{\lambda}{4K}
=\frac{\gamma}{K}.
\end{aligned}
\]
Thus both inequalities in \eqref{eq:gram-tail} hold.
\end{proof}

\begin{proposition}\label{prop:continuous}
Assume that \(\mathcal M\) has no nonzero type I
central summand. Under the standing assumptions and
\eqref{eq:main-index}, every \(a\in\mathfrak A_0\)
satisfies \(a^m=0\).
\end{proposition}

\begin{proof}
Fix \(a\in\mathfrak A_0\) and an integer \(n\geq2\).
Suppose that \(a^{n-1}\neq0\). We will prove that
\begin{equation}\eqlabel{eq:continuous-power-bound}
H_{n-1}-\frac{n-1}{n}\leq\pi C,
\end{equation}
where \(H_{n-1}=\sum_{k=1}^{n-1}1/k\).

Let \(0<\delta\leq1\), and choose
\(0<\eta<\delta/16\). By Lemma~\ref{lem:spectral},
\(a\) is quasinilpotent. Hence the series
\begin{equation*}
H_\eta=\sum_{k\geq0}\eta^{-2k}(a^k)^*a^k
 \end{equation*}
converges in norm. Indeed, for any \(0<\rho<\eta\),
the spectral-radius formula gives
\(\|a^k\|\leq\rho^k\) for all sufficiently large \(k\).
We have \(H_\eta\geq I\), and
\[
\begin{aligned}
a^*H_\eta a
&=\sum_{k\geq0}\eta^{-2k}(a^{k+1})^*a^{k+1}\\
&=\eta^2(H_\eta-I)
\leq\eta^2H_\eta.
\end{aligned}
\]
Set \(s=H_\eta^{1/2}\) and \(b=sas^{-1}\).
Then \(s\) is invertible and
\[
b^*b=s^{-1}a^*H_\eta as^{-1}
\leq\eta^2 I.
\]
Thus \(\|b\|\leq\eta\). Moreover,
\(b\) is quasinilpotent and \(b^{n-1}\neq0\).

Choose \(K>(16/\delta)^2\). By Lemma~\ref{lem:gram},
there exist a nonzero projection \(p\in\mathcal M\)
and a number \(\gamma>0\) such that, with
\[
G=\big[p(b^r)^*b^sp\big]_{r,s=0}^{n-1},
\qquad e=\operatorname{diag}(p,\ldots,p),
\]
we have
\begin{equation}\eqlabel{eq:continuous-gram}
G\geq\gamma e,
\qquad
\|b^np\|^2<\frac{\gamma}{K}.
\end{equation}
In particular, \(G\) is invertible in
\(M_n(p\mathcal Mp)\) and
\(\|G^{-1/2}\|\leq\gamma^{-1/2}\).

Define
\[
W=(p,bp,\ldots,b^{n-1}p),
\qquad
E=(0,\ldots,0,b^np).
\]
Then
\[
W^*W=G,\qquad bW=WS_n+E,
\]
where \(S_n\in M_n(p\mathcal Mp)\) is the lower
shift whose entries on the lower subdiagonal are \(p\)
and whose other entries are zero. Put
\[
\varepsilon=\|b^np\|,
\qquad
\kappa=\frac{\varepsilon}{\sqrt\gamma}.
\]
By \eqref{eq:continuous-gram},
\[
\|E\|=\varepsilon,\qquad
\kappa^2<\frac1K,
\]
and hence \(\kappa<\delta/16\).

Set
\(
V=WG^{-1/2}.
\)
Then \(V^*V=e\). Consequently, \(q=VV^*\) is a
nonzero projection in \(\mathcal M\), and \(\|V\|=1\).
The map
\[
X\longmapsto VXV^*
\]
is a unital \(*\)-isomorphism from
\(M_n(p\mathcal Mp)\) onto \(q\mathcal Mq\), with
inverse \(Y\mapsto V^*YV\). It is therefore isometric.
Put
\[
j=VS_nV^*.
\]
Since
\[
S_n^*S_n=\operatorname{diag}(p,\ldots,p,0),
\]
we have \(\|j\|=\|S_n\|=1\).

Let \(q'=I-q\), and define
\[
h_0=VG^{-1/2}V^*+q',
\qquad
h_0^{-1}=VG^{1/2}V^*+q'.
\]
Since \(V^*V=e\), these two elements are inverses.
In particular, \(h_0\) is positive and invertible.
Using \(W=VG^{1/2}\),we obtain
\[
\begin{aligned}
h_0 W &= V,  & h_0^{-1}q &= WV^*, \\
q'W   &= 0,  & q'h_0     &= q' = h_0^{-1}q'.
\end{aligned}
\]
Set \(c_0=h_0bh_0^{-1}\). From \(bW=WS_n+E\),
we obtain
\begin{equation*}
\begin{aligned}
qc_0q-j&=VG^{-1/2}V^*EV^*,\\
q'c_0q&=q'EV^*,\\
qc_0q'&=VG^{-1/2}V^*bq',\\
q'c_0q'&=q'bq'.
\end{aligned}
\end{equation*}
Consequently,
\begin{equation*}
\begin{aligned}
\|qc_0q-j\|&\leq\kappa,\\
\|q'c_0q\|&\leq\varepsilon,\\
\|qc_0q'\|&\leq\frac{\eta}{\sqrt\gamma},\\
\|q'c_0q'\|&\leq\eta.
\end{aligned}
\end{equation*}

For \(t>0\), let
\[
d_t=tq+q',
\qquad
d_t^{-1}=t^{-1}q+q',
\qquad
c=d_tc_0d_t^{-1}.
\]
The two diagonal blocks of \(c\) are unchanged,
the block \(qc_0q'\) is multiplied by \(t\), and
the block \(q'c_0q\) is multiplied by \(t^{-1}\).
Therefore,
\begin{equation*}
\|c-j\|
\leq\kappa+\eta+
\frac{t\eta}{\sqrt\gamma}+\frac{\varepsilon}{t}.
\end{equation*}
If \(\varepsilon>0\), choose
\[
t^2=\frac{\varepsilon\sqrt\gamma}{\eta}.
\]
Then
\[
\frac{t\eta}{\sqrt\gamma}
=\frac{\varepsilon}{t}
=\sqrt{\eta\kappa},
\]
and hence
\[
\|c-j\|
\leq\kappa+\eta+2\sqrt{\eta\kappa}
<\frac{\delta}{4}<\delta.
\]
If \(\varepsilon=0\), then \(\kappa=0\).
Choosing \(t>0\) sufficiently small gives
\[
\|c-j\|\leq\eta+\frac{t\eta}{\sqrt\gamma}
<\delta.
\]
In either case, \(c=hah^{-1}\), where
\(
h=d_th_0s
\)
is invertible in \(\mathcal M\). Thus
\begin{equation}\eqlabel{eq:continuous-shift-approx}
\|c-j\|<\delta.
\end{equation}

We now apply Lemma~\ref{lem:spectral} to \(c\).
For
\[
P_n(w)=\ii\sum_{k=1}^{n-1}\frac{w^k}{k},
\]
the polynomial real-part estimate gives
\[
\|P_n(c)\|
\leq2C\|\operatorname{Re}P_n(c)\|.
\]
Since \(\|j\|=1\) and \(\|c-j\|<\delta\leq1\),
we have \(\|c\|\leq2\). The identity
\[
c^k-j^k
=\sum_{\ell=0}^{k-1}
c^{k-1-\ell}(c-j)j^\ell
\]
therefore yields
\[
\|c^k-j^k\|
\leq k2^{k-1}\delta.
\]
It follows that
\[
\|P_n(c)-P_n(j)\|
\leq L_n\delta,
\qquad
L_n=\sum_{k=1}^{n-1}2^{k-1}
=2^{n-1}-1.
\]
Using the contractivity of the real-part map, we obtain
\[
\begin{aligned}
\|P_n(j)\|
&\leq\|P_n(c)\|+L_n\delta\\
&\leq2C\|\operatorname{Re}P_n(c)\|
     +L_n\delta\\
&\leq2C\|\operatorname{Re}P_n(j)\|
     +(1+2C)L_n\delta.
\end{aligned}
\]

By the isometric \(*\)-isomorphism above and
\eqref{eq:shift-estimate},
\[
\|P_n(j)\|
\geq H_{n-1}-\frac{n-1}{n},
\qquad
\|\operatorname{Re}P_n(j)\|
\leq\frac{\pi}{2}.
\]
Thus
\[
H_{n-1}-\frac{n-1}{n}
\leq\pi C+(1+2C)L_n\delta.
\]
Since \(n\) is fixed and \(\delta>0\) is arbitrary,
letting \(\delta\downarrow0\) gives
\[
H_{n-1}-\frac{n-1}{n}\leq\pi C.
\]
This proves \eqref{eq:continuous-power-bound}.

Finally, choose \(m\geq1\) such that
\[
H_m-\frac{m}{m+1}>\pi C,
\]
as permitted by \eqref{eq:main-index}.
If \(a^m\neq0\), we may take \(n=m+1\) in the
preceding argument, obtaining
\[
H_m-\frac{m}{m+1}\leq\pi C,
\]
a contradiction. Hence \(a^m=0\).
\end{proof}
\section{Proof of the main theorem}
\label{sec:nest}

\begin{proof}[Proof of Theorem~\ref{thm:main}]
Fix $C>0$ with $\|T\|\leq C$. Since $H_m\to\infty$, choose
\(m\) satisfying \eqref{eq:main-index}, and put
\[
N=2^m-1.
\]
Then \(N\geq m\).

By \eqref{eq:type-split}, the analytic ideal
decomposes according to the type I, II and III
central projections, giving
\[
\mathfrak A_0
=z_{\mathrm I}\mathfrak A_0
\oplus z_{\mathrm {II}}\mathfrak A_0
\oplus z_{\mathrm {III}}\mathfrak A_0.
\]
By Proposition~\ref{prop:type-i},
\[
(z_{\mathrm I}\mathfrak A_0)^m=\{0\}.
\]
On each of the type II and type III summands,
Proposition~\ref{prop:continuous} shows that every
element of the corresponding analytic ideal has
zero \(m\)-th power. By the Nagata--Higman theorem,
in the form of Higman's bound \cite{Higman},
we obtain
\[
(z_{\mathrm {II}}\mathfrak A_0)^N=\{0\},
\qquad
(z_{\mathrm {III}}\mathfrak A_0)^N=\{0\}.
\]
Since \(N\geq m\), the same conclusion holds for
the type I summand. Thus, for arbitrary
\(a_1,\ldots,a_N\in\mathfrak A_0\), centrality of
the type projections gives
\[
\begin{aligned}
a_1\cdots a_N
&=\sum_{j\in\{\mathrm I,\mathrm {II},\mathrm {III}\}}
(z_ja_1)\cdots(z_ja_N)\\
&=0.
\end{aligned}
\]
Consequently,
\begin{equation}\eqlabel{eq:global-nilpotence}
\mathfrak A_0^N=\{0\}.
\end{equation}

We now apply the triangular form theorem of
Ji, Ohwada and Saito
\cite[Proposition~3.1 and Theorem~3.2]
{JOSTri}.
Represent \(\mathcal M\) faithfully and normally
on an infinite-dimensional Hilbert space \(H\) (taking a countable amplification if necessary), and let \(P_n\) be the
orthogonal projection onto
\[
\overline{\operatorname{span}}\{a\xi:a\in\mathfrak A_0^n,\ \xi\in H\},
\qquad n\geq1,
\]
and set \(P_0=I\). By \eqref{eq:global-nilpotence},
\(P_N=0\). Proposition~3.1 of
\cite{JOSTri} shows that
each \(P_n\) belongs to the center of
\(\mathfrak D\). Hence
\[
I=P_0\geq P_1\geq\cdots\geq P_N=0
\]
is a decreasing chain in \(\mathfrak D\).

In particular, $\bigcap_{n\geq0}P_nH=\{0\}$, so \(\mathfrak A\) is pure in the
sense of \cite{JOSTri}.
By Theorem~3.2 of that paper, \(\mathfrak A\)
is the nest subalgebra of this nest. Moreover,
the same proposition gives
\[
E_n\mathcal M E_n\subseteq\mathfrak D,
\qquad
E_n=P_n-P_{n+1},
\quad 0\leq n<N.
\]
Since \(E_n\in\mathfrak D\), we conclude that
\[
E_n\mathcal M E_n=E_n\mathfrak D E_n.
\]
After deleting repeated projections and listing the remaining ones in
increasing order, we obtain a nest with
at most \(N\) nonzero increments. On the type I summand the same
argument starts with $(z_{\mathrm I}\mathfrak A_0)^m=\{0\}$ and gives
at most $m$ nonzero increments. This completes
the proof.
\end{proof}

\section{Failure of the central type decomposition}\label{sec:example}

Under \eqref{f11}, the central type projections of $\M$ belong to
$\D$, so the type decomposition of $\M$ restricts to $\A$.
We show that this decomposition can fail even when $\A$ is maximal
subdiagonal. The construction uses the following elementary lemma.

\begin{lemma}\label{lem:composition}
Let $\mathfrak D\subseteq\mathcal N\subseteq\mathcal M$ be von Neumann
algebras, with $\mathcal M$ $\sigma$-finite, and let
\[
\Psi:\mathcal M\to\mathcal N,\qquad
\rho:\mathcal N\to\mathfrak D
\]
be faithful normal conditional expectations.
Suppose that $\mathcal B$ is maximal subdiagonal in $\mathcal M$
with respect to $\Psi$ and that $\mathcal A$ is maximal subdiagonal
in $\mathcal N$ with respect to $\rho$. Put
$\mathcal B_0=\mathcal B\cap\ker\Psi$. Then
\[
\mathfrak A=\mathcal A+\mathcal B_0
\]
is maximal subdiagonal in $\mathcal M$ with respect to
$\Phi=\rho\circ\Psi$, with diagonal $\mathfrak D$.
\end{lemma}

\begin{proof}
Since $\mathcal N\subseteq\mathcal B$, we have
\[
\mathfrak A=\{b\in\mathcal B:\Psi(b)\in\mathcal A\}.
\]
Thus $\mathfrak A$ is a $\sigma$-weakly closed unital algebra,
and $\Phi$ is multiplicative on $\mathfrak A$.
Since $\mathcal B\cap\mathcal B^*=\mathcal N$ and
$\mathfrak A\cap\mathcal N=\mathcal A$, it follows that
$\mathfrak A\cap\mathfrak A^*=\mathfrak D$.
The $\sigma$-weak closure of $\mathfrak A+\mathfrak A^*$ contains
$\mathcal N$, by the subdiagonality of $\mathcal A$, and it contains
$\mathcal B_0+\mathcal B_0^*$. As
$\mathcal B=\mathcal N+\mathcal B_0$, this closure contains
$\mathcal B+\mathcal B^*$ and hence equals $\mathcal M$.

To prove maximality, let $\mathcal C$ be a subdiagonal algebra
with respect to $\Phi$ containing $\mathfrak A$, and fix
$x\in\mathcal C$. For $b\in\mathcal B_0$ and $n\in\mathcal N$,
we have $bn\in\mathcal B_0\subseteq\mathfrak A\cap\ker\Phi$.
Hence
\[
0=\Phi(xbn)=\rho\bigl(\Psi(xb)n\bigr).
\]
Taking $n=\Psi(xb)^*$ and using the faithfulness of $\rho$, we get
$\Psi(xb)=0$ for every $b\in\mathcal B_0$. The one-sided
characterization of maximal subdiagonal algebras
\cite[Theorem~2.2]{jis} gives $x\in\mathcal B$.
Similarly, for every $a\in\mathcal A\cap\ker\rho$,
\[
\rho\bigl(\Psi(x)a\bigr)=\Phi(xa)=0.
\]
The same characterization applied to $\mathcal A$ gives
$\Psi(x)\in\mathcal A$. Thus $x\in\mathfrak A$, proving maximality.
\end{proof}

\begin{theorem}\label{thm:example}
For every $0<\lambda<1$ there exist a $\sigma$-finite von Neumann
algebra $\M_\lambda$ with separable predual and a maximal subdiagonal
algebra $\A_\lambda$ in $\M_\lambda$ such that the three central
type projections of $\M_\lambda$ are nonzero and
\[
z_j\notin\A_\lambda+\A_\lambda^*,
\qquad j\in\{\mathrm I,\mathrm{II},\mathrm{III}\}.
\]
The type III summand is the tensor product of an abelian von Neumann
algebra with a factor of type $\mathrm{III}_\lambda$.
\end{theorem}

\begin{proof}
\emph{Step 1. The three type summands.}
Fix $0<\lambda<1$ and put $D=L^\infty(X,\mu)$, where
$X=\mathbb R/\mathbb Z$ has normalized Lebesgue measure.
Set $N_{\mathrm I}=D$. An irrational rotation $T_2$ of $X$ is free,
ergodic, and measure preserving, so its crossed product with $D$
is a factor of type $\mathrm{II}_1$.

By \cite[Theorem~1]{KS}, there exists an ergodic nonsingular
Bernoulli shift of type $\mathrm{III}_\lambda$ with nonatomic
coordinate measures. It is essentially free, since a point fixed
by a nonzero power must have two prescribed coordinates equal.
Transport the shift to $(X,\mu)$ and denote it by $T_3$.
Let $\alpha_{\mathrm{II}}$ and $\alpha_{\mathrm{III}}$ be the
automorphisms of $D$ induced by $T_2$ and $T_3$, respectively, and put
\[
N_j=D\rtimes_{\alpha_j}\mathbb Z,
\qquad j\in\{\mathrm{II},\mathrm{III}\}.
\]
By the group-measure-space type classification
\cite[Corollary~3.3.4]{Connes}, $N_{\mathrm{III}}$ is a factor
of type $\mathrm{III}_\lambda$.

\emph{Step 2. The iterated construction.}
Let $m$ be normalized Lebesgue measure on $\T$, and partition $\T$
into three arcs $S_{\mathrm I},S_{\mathrm{II}},S_{\mathrm{III}}$
of positive measure. Put
\[
D_j=L^\infty(S_j)\bar\otimes D,\qquad
\M_\lambda=\bigoplus_j L^\infty(S_j)\bar\otimes N_j.
\]
Restriction to the arcs identifies $\bigoplus_j D_j$ with
$\mathcal L=L^\infty(\T)\bar\otimes D$.

For $j=\mathrm{II},\mathrm{III}$, let
$\beta_j=\operatorname{id}\otimes\alpha_j$ on $D_j$. Under the
natural identification
\[
D_j\rtimes_{\beta_j}\mathbb Z
   =L^\infty(S_j)\bar\otimes N_j,
\]
take $B_j=D_j\rtimes_{\beta_j}\mathbb Z_+$, the analytic crossed
product generated by $D_j$ and the implementing unitary
\cite{MMS}. It is maximal subdiagonal with respect to the canonical
expectation $E_j$ onto $D_j$ \cite[Section~2]{MS}.
Set $B_{\mathrm I}=D_{\mathrm I}$ and
$E_{\mathrm I}=\operatorname{id}_{D_{\mathrm I}}$.
Then $\mathfrak B=\bigoplus_j B_j$ is maximal subdiagonal in
$\M_\lambda$ with respect to $E=\bigoplus_j E_j$.
Indeed, the three summand projections belong to its diagonal
$\mathcal L$, so every subdiagonal extension for $E$ decomposes
along these projections.

Inside $\mathcal L$, take the algebra $H^\infty(\T,D)$ of
$D$-valued functions whose negative Fourier coefficients vanish.
This is the analytic crossed product for the identity automorphism
of $D$, so it is maximal subdiagonal with respect to
\[
\Phi_0(F)=\int_\T F(\zeta)\,dm(\zeta),
\]
where $D$ is identified with the constant functions on $\T$.
By Lemma~\ref{lem:composition},
\begin{equation}\eqlabel{eq:exampleA}
\A_\lambda
   =H^\infty(\T,D)+(\mathfrak B\cap\ker E)
\end{equation}
is maximal subdiagonal in $\M_\lambda$ with respect to
$\Phi_\lambda=\Phi_0\circ E$, with diagonal $D$.

\emph{Step 3. The central type projections.}
The three summands of $\M_\lambda$ have separable predual and are
of types I, II, and III, respectively. In particular, $\M_\lambda$
has separable predual and is $\sigma$-finite. Its central type
projections are $z_j=\chi_{S_j}\otimes I$. Since $z_j\in\mathcal L$,
\[
\Phi_\lambda(z_j)=m(S_j)I,\qquad 0<m(S_j)<1.
\]
Thus $\Phi_\lambda(z_j)\ne z_j$, so $z_j\notin D$.
By Proposition~\ref{prop:center},
$z_j\notin\A_\lambda+\A_\lambda^*$ for each $j$. Hence the type
decomposition of $\M_\lambda$ does not restrict to $\A_\lambda$.
\end{proof}

\textbf{Acknowledgements}
 The development and refinement of the mathematical arguments in this manuscript benefited from discussions with ChatGPT. All AI-assisted contributions have been carefully reviewed and verified by the authors, who take full responsibility for the content of the manuscript.


\begin{thebibliography}{99}

\bibitem{AAP} C.~A. Akemann, J. Anderson and G.~K. Pedersen,
Excising states of $C^*$-algebras, \emph{Canad. J. Math.}
\textbf{38} (1986), 1239--1260.

\bibitem{Arv} W.~B. Arveson, Analyticity in operator algebras,
\emph{Amer. J. Math.} \textbf{89} (1967), 578--642.

\bibitem{Brown} N.~P. Brown, Excision and a theorem of Popa,
\emph{J. Operator Theory} \textbf{54} (2005), 3--8.

\bibitem{Connes} A. Connes, Une classification des facteurs de type III,
\emph{Ann. Sci. \'Ecole Norm. Sup.} (4) \textbf{6} (1973), 133--252.

\bibitem{dav} E.~B. Davies, \emph{Linear Operators and Their Spectra},
Cambridge Studies in Advanced Mathematics, vol.~106, Cambridge
University Press, Cambridge, 2007.

\bibitem{Higman} G. Higman, On a conjecture of Nagata,
\emph{Proc. Cambridge Philos. Soc.} \textbf{52} (1956), 1--4.

\bibitem{JOS} G. Ji, T. Ohwada and K.-S. Saito, Certain structure
of subdiagonal algebras, \emph{J. Operator Theory} \textbf{39}
(1998), 309--317.

\bibitem{JOSTri} G. Ji, T. Ohwada and K.-S. Saito, Triangular forms
of subdiagonal algebras, \emph{Hokkaido Math. J.} \textbf{27}
(1998), 545--552.

\bibitem{jis} G. Ji and K.-S. Saito, Factorization in subdiagonal
algebras, \emph{J. Funct. Anal.} \textbf{159} (1998), 191--202.

\bibitem{KS} Z. Kosloff and T. Soo, The orbital equivalence of
Bernoulli actions and their Sinai factors, \emph{J. Mod. Dyn.}
\textbf{17} (2021), 145--182.

\bibitem{McIntosh}
A. McIntosh, On the closed graph theorem,
\emph{Proc. Amer. Math. Soc.} \textbf{20} (1969), 397--404.


\bibitem{MMS}
M. McAsey, P. S. Muhly and K.-S. Saito,
Nonselfadjoint crossed products (invariant subspaces and maximality),
\emph{Trans. Amer. Math. Soc.} \textbf{248} (1979), 381--409.

\bibitem{MS}
P. S. Muhly and K.-S. Saito,
Analytic crossed products and outer conjugacy classes of automorphisms
of von Neumann algebras,
\emph{Math. Scand.} \textbf{58} (1986), 55--68.

\bibitem{Tak} M. Takesaki, \emph{Theory of Operator Algebras I},
Springer-Verlag, New York, 1979.

\bibitem{TV} H. Thiel and E. Vilalta, Nowhere scattered
$C^*$-algebras, \emph{J. Noncommut. Geom.} \textbf{18}
(2024), 231--263.

\end{thebibliography}
\end{document}